\documentclass[11pt,a4paper]{article}
\usepackage[T1]{fontenc}
\usepackage[utf8]{inputenc}
\usepackage[british]{babel}
\usepackage{amsmath,amssymb,amsthm,mathtools}
\usepackage{graphicx}
\usepackage{booktabs}
\usepackage{placeins}
\usepackage[margin=27mm]{geometry}
\usepackage{mathptmx}
\usepackage{microtype}
\usepackage{xcolor}
\usepackage{hyperref}
\hypersetup{
 colorlinks=true,linkcolor=black,citecolor=black,urlcolor=blue,
 pdftitle={Sharkovsky ordering in the tangent map},
 pdfauthor={Henrique M. Oliveira},
 pdfkeywords={Sharkovsky ordering; periodic orbit forcing; tangent family; symmetry quotient; Markov matrices}
}
\newtheorem{theorem}{Theorem}[section]
\newtheorem{proposition}[theorem]{Proposition}
\newtheorem{lemma}[theorem]{Lemma}

\theoremstyle{remark}

\newcommand{\Per}{\operatorname{Per}}
\DeclareMathOperator{\sgn}{sgn}
\newcommand{\Sh}{\succ}
\newcommand{\id}{\mathrm{id}}
\newcommand{\N}{\mathbb N}
\newcommand{\artanh}{\operatorname{artanh}}
\newcommand{\Sch}{\mathcal S}

\title{Sharkovsky ordering in the tangent map}
\author{Henrique M. Oliveira\\[4pt]
\small Centro de An\'alise Matem\'atica, Geometria e Sistemas Din\^amicos (CAMGSD),\\
\small Departamento de Matem\'atica, Instituto Superior T\'ecnico,\\
\small Universidade de Lisboa, Av. Rovisco Pais 1, 1049--001 Lisbon, Portugal\\[3pt]
\small \href{mailto:henrique.m.oliveira@tecnico.ulisboa.pt}{\texttt{henrique.m.oliveira@tecnico.ulisboa.pt}}\\[2pt]
\small ORCID: \href{https://orcid.org/0000-0002-3346-4915}{0000-0002-3346-4915}}
\date{}
\begin{document}
\maketitle
\begin{abstract}
We determine the period-forcing relation for the three-branch real return of
$z\mapsto i\beta\tan z$. It is the Sharkovsky order with period two
removed, together with the implication from two to one. Every nonempty
terminal subset of the restricted order occurs. The proof combines a
continuous symmetry quotient with the orientation of its periodic
returns. We also determine the two parameter intervals supporting
two-cycles and the exact threshold for three-cycles.
\end{abstract}



\section{Introduction}\label{sec:introduction}

Sharkovsky's theorem orders the least periods of a continuous interval
map: the existence of one period forces every period that follows it
\cite{Sharkovsky1964,Sharkovsky1995}. With $\mathbb N=\{1,2,3,\ldots\}$,
write $n\Sh m$ when $n$ strictly precedes $m$ in the order
\begin{equation}\label{intro:Sharkovsky}
 \begin{gathered}
 3\Sh5\Sh7\Sh\cdots\Sh
 2\!\cdot\!3\Sh2\!\cdot\!5\Sh2\!\cdot\!7\Sh\cdots\\
 \Sh2^2\!\cdot\!3\Sh2^2\!\cdot\!5\Sh\cdots\Sh\cdots
 \Sh2^k\Sh\cdots\Sh8\Sh4\Sh2\Sh1.
 \end{gathered}
\end{equation}
Every nonempty terminal subset is the period set of a continuous
interval map. Here terminal means that membership of $n$ entails
membership of every $m$ with $n\Sh m$. This includes the set of all
powers of two, which has no first element. Period three forces every
period and also gives the chaotic behaviour established by Li and
Yorke \cite{LiYorke1975}.

In this article, I study how this order changes for the real return map of the complex
tangent family. For $\lambda\in\mathbb C\setminus\{0\}$, put
$\mathcal F_\lambda(z)=\lambda\tan z$. Its poles are
$\pi/2+k\pi$, $k\in\mathbb Z$, and its asymptotic values are
$\pm i\lambda$. On the imaginary parameter axis, $\lambda=i\beta$
with $\beta>0$, the real and imaginary axes are exchanged:
\[
 \mathcal F_{i\beta}(x)=i\beta\tan x,
 \qquad \mathcal F_{i\beta}(iy)=-\beta\tanh y.
\]
The second iterate on the real axis is therefore
\begin{equation}\label{intro:return}
 g_\beta(x)=\mathcal F_{i\beta}^{\,2}(x)
          =-\beta\tanh(\beta\tan x).
\end{equation}
Where defined, its images lie in $(-\beta,\beta)$. For
$\pi/2<\beta<3\pi/2$, its restriction to this interval has two
discontinuities and three strictly decreasing branches.

This article is dedicated to the memory of Robert L. Devaney,
whose work with Linda Keen \cite{DevaneyKeen1988} helped shape
the study of the complex tangent family. Keen and Kotus developed
its theory further \cite{KeenKotus1997} and subsequently obtained a
Sharkovsky-like ordering of
the periods of hyperbolic components on the imaginary parameter axis
\cite{KeenKotus2002}. Parabolic perturbations were examined by Keen
and Yuan \cite{KeenYuan2006}, and Chen, Jiang and Keen developed the
cycle-doubling, cycle-merging and renormalisation theory on this slice
\cite{ChenJiangKeen2018}. The return to the imaginary axis was also
studied by Oliveira and Sousa Ramos \cite{OliveiraSousaRamos2005}.
The symbolic treatment of odd discontinuous bimodal maps in
\cite{Oliveira2015} relates their Markov matrices and kneading determinants.

The question here concerns all periodic orbits at a fixed parameter,
counting only orbits for which every iterate is defined. The central
observation is that identifying $x$ with $-x$ removes the
discontinuities: under $q(x)=x^2$, the two one-sided limits at each
pole have the same image. The resulting quotient is a continuous
interval map. A quotient cycle lifts either to
two reflected cycles of the same period or to one cycle of twice that
period. The distinction is determined by the sign of the return.

For $\beta\leq\pi$ the quotient is unimodal. Combining the lifting
rule with the orientation refinement of Sharkovsky's theorem proved
by Anu\v{s}i\'{c}, Bruin and \v{C}in\v{c}
\cite{AnusicBruinCinc2020} gives the period implications for $g_\beta$.
Realisation of all the resulting spectra uses the unimodal patterns
of \v{S}tefan \cite{Stefan1977} and Blokh and Coven
\cite{BlokhCoven1996}, together with the full-family theorem of
de Melo and van Strien
\cite[Chapter~II, Section~4]{deMeloVanStrien1993}.
Burns and Hasselblatt \cite{BurnsHasselblatt2011} give a direct account
of classical forcing and realisation. The role of branch orientation
also fits naturally into kneading theory \cite{MilnorThurston1988};
the effect of critical regularity in related unimodal families was
studied in \cite{OliveiraSousaRamosSchwarzian2003}.
Silva and Sousa Ramos studied topological invariants and renormalisation
of Lorenz maps \cite{SilvaSousaRamos2002} and developed a unified kneading
formalism for the four combinations of branch orientation in interval
maps with two monotone branches \cite{SilvaSousaRamos2003}.

The resulting forcing order is the Sharkovsky chain with two removed,
together with $2\to1$. Every nonempty terminal subset of the restricted
chain is realised. The two parameter intervals supporting period two
and the exact threshold for period three are also determined.

Section~\ref{sec:setting} states the main theorem.
Section~\ref{sec:forcing} proves the forcing relation in the unimodal
range. Sections~\ref{sec:geometry}--\ref{real:sec} establish the analytic
properties, classify the lower parameter regimes, and realise the
admissible spectra. Section~\ref{upper:sec} treats the upper range,
and Section~\ref{sec:incomparable} completes the main proof.
Section~\ref{sec:context} discusses the complex tangent family;
Appendix~\ref{sec:markov} gives the matrix formulation of the return signs.

\section{The real return map and the main theorem}\label{sec:setting}

Write $c=\pi/2$. Consider
\begin{equation}\label{eq:family}
 g_\beta(x)=-\beta\tanh(\beta\tan x),\qquad
 x\in[-\beta,\beta]\setminus\{-c,c\},\qquad c<\beta<3c.
\end{equation}
An orbit is \emph{regular} if all its forward iterates are defined and
avoid the poles. For any map $F$, $\Per(F)$ denotes the set of least
periods of its regular periodic orbits. A map is strictly unimodal if it is continuous,
strictly increasing up to a unique turning point, and strictly decreasing
after it. The two maximal intervals of monotonicity are its \emph{laps}. Endpoints $\pm\beta$ may be retained in the domain;
they cannot be periodic, since every regular image has modulus strictly
less than $\beta$.

The quotient by $q(x)=x^2$ is the continuous interval map
\begin{equation}\label{eq:quotient}
 T_\beta(u)=
 \begin{cases}
 \beta^2\tanh^2(\beta\tan\sqrt u),&u\ne c^2,\\
 \beta^2,&u=c^2,
 \end{cases}
 \qquad 0\le u\le\beta^2.
\end{equation}
Oddness gives $qg_\beta=T_\beta q$ away from the poles. The matching squared
one-sided limits give continuity at $c^2$. The quotient is unimodal for
$c<\beta\le\pi$. For $\pi<\beta<3c$ it has a maximum at $c^2$ and a minimum
at $\pi^2$.

\begin{figure}[htbp]
\centering
\includegraphics[width=\textwidth]{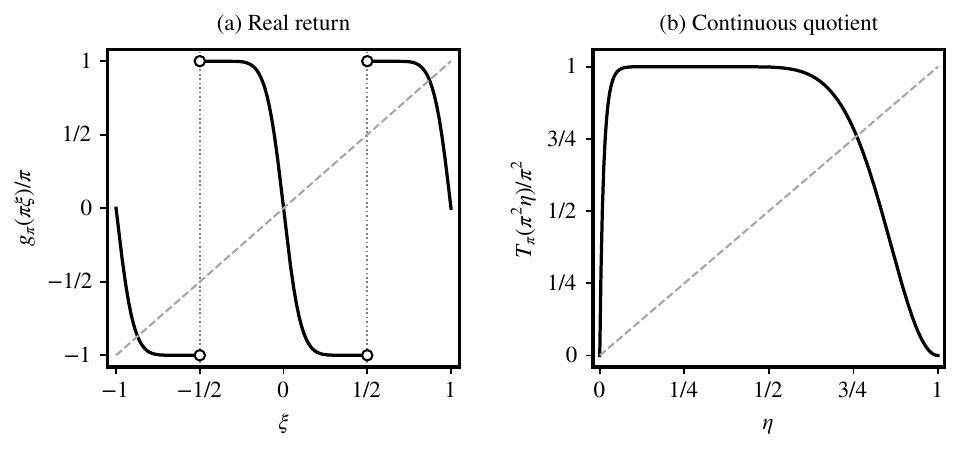}
\caption{The scaled graphs $g_\pi(\pi\xi)/\pi$ and
$T_\pi(\pi^2\eta)/\pi^2$ at
$\beta=\pi$.  The dotted vertical lines in the left panel mark the two
poles, and the open circles indicate the excluded one-sided values.  The
quotient under $\eta=\xi^2$ identifies the symmetric sides and extends
continuously at $\eta=1/4$.  The grey dashed line is the identity.}
\label{fig:map-quotient}
\end{figure}

For $n\in\N$, define the Sharkovsky tails
\[
 S(n)=\{n\}\cup\{m\in\N:n\Sh m\},\qquad
 S(2^\infty)=\{1,2,4,8,\ldots\}.
\]
A period $n$ \emph{universally forces} a period $m$ in this family if
every $g_\beta$ with a regular $n$-cycle also has a regular $m$-cycle.

\begin{theorem}\label{thm:main}
For every $c<\beta<3c$,
\[
 n\in\Per(g_\beta),\qquad n\Sh m,\qquad m\ne2
 \quad\Longrightarrow\quad m\in\Per(g_\beta).
\]
In the lower range $c<\beta<\pi$, the possible spectra are exactly
\[
 \{1,2\},\qquad S(n)\setminus\{2\}\quad(n\in\N\setminus\{2\}),
 \qquad S(2^\infty)\setminus\{2\},
\]
and every displayed set is realised.
In the full range $c<\beta<3c$, the only additional spectrum is $\N$.
Apart from reflexivity, there are no universal period implications other
than the restricted Sharkovsky order and $2\to1$.
\end{theorem}

\section{Lifting and forcing}\label{sec:forcing}

\subsection{Lifting periodic orbits}\label{sec:lift}

In this section, $F$ is an odd map on a compact symmetric interval,
with $F(0)=0$ and finitely many symmetric cuts, and $T$ is its continuous
quotient under $q(x)=x^2$. A quotient cycle is regular when its lifts
avoid the cuts. A cycle is \emph{symmetric} when reflection leaves it
invariant; two cycles are \emph{reflected} when reflection exchanges them.
For a regular nonzero $T$-cycle $C=(u_0,\ldots,u_{n-1})$ of least
period $n$, define
\[
 \sigma(u)=\sgn F(\sqrt u),\qquad
 \varepsilon(C)=\prod_{j=0}^{n-1}\sigma(u_j).
\]
The value $\varepsilon(C)$ is its return sign. A nonzero periodic
orbit cannot contain zero.

\begin{proposition}\label{prop:lift}
A regular nonzero quotient cycle of least period $n$ lifts to two
distinct reflected $F$-cycles of least period $n$ if
$\varepsilon(C)=+1$, and to one symmetric $F$-cycle of least period $2n$
if $\varepsilon(C)=-1$.
\end{proposition}
\begin{proof}
For $x=\sqrt{u_0}$, oddness gives
$F^n(x)=\varepsilon(C)x$. If the sign is positive, the orbit of $x$
is periodic, and its reflection is disjoint from it. Indeed, an equality
$F^j(x)=-x$ with $0<j<n$ would contradict the minimal quotient period.
If the sign is negative, $F^{2n}(x)=x$ by oddness and $F^n(x)\ne x$.
Every original period is divisible by the least quotient period, so
the asserted periods are minimal.
\end{proof}

Suppose now that all branches of $F$ are differentiable with $F'<0$.
For a regular nonzero quotient orbit,
\[
 T'(u)=\frac{F(\sqrt u)F'(\sqrt u)}{\sqrt u}.
\]
A cycle is \emph{orientation preserving} or \emph{orientation reversing}
when its local return is increasing or decreasing, respectively. Its
\emph{return orientation} is $\tau(C)=\sgn (T^n)'(u_0)$. Then
\begin{equation}\label{eq:orientation}
 \varepsilon(C)=(-1)^n\tau(C).
\end{equation}
Thus its lifted least period is
\begin{equation}\label{eq:period-rule}
 \mathcal L(n,\tau)=
 \begin{cases}
 n,&\tau=(-1)^n,\\
 2n,&\tau\ne(-1)^n.
 \end{cases}
\end{equation}

A tangent quotient cycle is called \emph{virtual} when it contains the
filled pole $c^2$. Since $T_\beta^{-1}(\{\beta^2\})=\{c^2\}$, this is
equivalent to containing $\beta^2$. All other quotient cycles are regular.

\subsection{The forcing relation and the exception at two}

For the rest of this subsection, $F$ has differentiable branches with
$F'<0$, its continuous quotient $T$ is strictly unimodal, and the cuts
of $F$ lie over the turning point of $T$. Fix a $T$-cycle of least
period $n$. I use the following orientation refinement of Sharkovsky's
theorem.
\begin{lemma}[Anu\v{s}i\'{c}--Bruin--\v{C}in\v{c}]\label{lem:ABC}
For every $n\Sh m$, $m>1$, there are an orientation-reversing cycle
of period $m$ and either an orientation-preserving cycle of period $m$
or an orientation-reversing cycle of period $m/2$. If the given
$n$-cycle is orientation reversing, the same conclusions hold for $m=n$.
\end{lemma}
This is \cite[Lemma~3.1]{AnusicBruinCinc2020}. The alternative with
period $m/2$ requires $m$ even. A locally monotone return cannot contain
the strict turning point of the unimodal map, so the cycles supplied by
this lemma are regular for the tangent lift.

\begin{lemma}\label{lem:transfer}
Under the hypotheses of Lemma~\ref{lem:ABC}, every target period $m>2$
in that lemma occurs in the decreasing odd lift $F$.
\end{lemma}
\begin{proof}
If $m$ is odd, the orientation-reversing $m$-cycle lifts with period $m$ by
\eqref{eq:period-rule}.

If $4\mid m$, the second alternative gives either an
orientation-preserving $m$-cycle, which lifts with period $m$, or an
orientation-reversing $m/2$-cycle. Since $m/2$ is even,
the latter lifts with period $2(m/2)=m$.

Finally, let $m=2r$ with $r>1$ odd. An orientation-preserving
$m$-cycle again suffices.
Otherwise there is an orientation-reversing $r$-cycle. Apply
Lemma~\ref{lem:ABC} to this cycle using its equality clause at $m=n=r$.
Since $r/2$ is not an integer, an orientation-preserving $r$-cycle
exists. As $r$ is odd,
that cycle lifts with period $2r=m$.

For $m=2$ the second alternative may give only a fixed point with
orientation-reversing return.
The equality clause cannot then be applied, because the lemma assumes
$m>1$. This is the sole exception in the argument.
\end{proof}

\begin{theorem}\label{thm:unimodal}
The periods of $F$ satisfy
\[
 n\in\Per(F),\qquad n\Sh m,\qquad m\ne2
 \quad\Longrightarrow\quad m\in\Per(F).
\]
\end{theorem}
\begin{proof}
The target $m=1$ is provided by zero. Suppose $m>2$.
An original cycle of period $n$ projects to a quotient cycle of period
$n$ or $r=n/2$.

In the first case apply Lemma~\ref{lem:transfer}.
In the second case the return sign is negative. If $r$ is not a power of
two, $r\Sh n$, hence $r\Sh m$, and the same lemma applies.
If $r=2^j\ge2$, the projected cycle is orientation reversing by
\eqref{eq:orientation}. Every $m>2$ forced by $n=2r$ is a power of two
with $m\le r$. For $m<r$, apply the strict-inequality clause;
$m=r$ is covered by the equality clause for the orientation-reversing $r$-cycle.
The remaining case $r=1$, $n=2$, has no target $m>2$.
\end{proof}

For \eqref{eq:family}, the quotient \eqref{eq:quotient} is unimodal when
$c<\beta\le\pi$, and all regular branches have negative derivative.
Theorem~\ref{thm:unimodal} gives the forcing implication in this range.

\section{Analytic properties of the map}\label{sec:geometry}

Throughout this section $c<\beta<3c$. The concavity of the central
branch will control the two-cycle equations in both parameter ranges.
The continuous quotient also has a strictly negative Schwarzian
derivative away from its critical points.

\subsection{The central branch and its inverse}

Introduce the increasing homeomorphism
\begin{equation}
  H_\beta:[0,c]\longrightarrow[0,\beta],\qquad
  H_\beta(x)=\beta\tanh(\beta\tan x)\quad(0\leq x<c),
  \qquad H_\beta(c)=\beta.
  \label{upper:H}
\end{equation}
Its inverse is
\begin{equation}
  H_\beta^{-1}(y)
  =\arctan\!\left(\frac{1}{\beta}
       \operatorname{artanh}\frac{y}{\beta}\right),
       \qquad 0\leq y<\beta,
  \qquad H_\beta^{-1}(\beta)=c.
  \label{upper:inverse}
\end{equation}
The extension in \eqref{upper:H} is smooth at $c$, with
$H_\beta'(c)=0$. This follows, for example, from the exponential decay of
$1-\tanh(\beta\tan x)$ as $x\uparrow c$. On the positive half of the domain,
\begin{equation}
  g_\beta(x)=
  \begin{cases}
    -H_\beta(x),&0<x<c,\\
    H_\beta(\pi-x),&c<x<\min\{\beta,\pi\},\\
    -H_\beta(x-\pi),&\pi<x<\beta.
  \end{cases}
  \label{upper:positivebranches}
\end{equation}
The last interval is empty when $\beta\leq\pi$. Also
$g_\beta(\pi)=0$ whenever $\pi\leq\beta$.

\begin{lemma}
\label{upper:concavity}
The function $H_\beta$ is strictly concave on $(0,c)$, and
$H_\beta(x)>x$ for $0<x\leq c$.
\end{lemma}

\begin{proof}
For $y>0$,
\begin{equation}
  \tanh y>\frac{y}{1+y^2}.
  \label{upper:tanhineq}
\end{equation}
Indeed, the function
$(1+y^2)\sinh y-y\cosh y$ vanishes at zero and has derivative
$y\sinh y+y^2\cosh y>0$.

Writing $t=\tan x>0$, differentiation gives
\[
 H_\beta''(x)
 =2\beta^2(1+t^2)\operatorname{sech}^2(\beta t)
   \bigl[t-\beta(1+t^2)\tanh(\beta t)\bigr].
\]
By \eqref{upper:tanhineq} and $\beta>1$,
\[
 \beta(1+t^2)\tanh(\beta t)
 >\frac{\beta^2t(1+t^2)}{1+\beta^2t^2}>t.
\]
Thus $H_\beta''(x)<0$. Concavity and the endpoint values imply
$H_\beta(x)\geq\beta x/c>x$ for $0<x\leq c$, which proves
the final assertion.
\end{proof}

\subsection{The Schwarzian derivative of the quotient}

For a $C^3$ map $f$ with $f'\ne0$, its Schwarzian derivative is
\[
 \Sch f=\frac{f^{(3)}}{f'}-\frac32\left(\frac{f''}{f'}\right)^2.
\]
The quotient is smooth, including at its flat maximum $c^2$.

\begin{proposition}[Schwarzian derivative of the quotient]\label{prop:quotient-schwarzian}
For every $c<\beta<3c$, the quotient $T_\beta$ has strictly negative
Schwarzian derivative wherever $T_\beta'$ is nonzero. At the endpoint
$u=0$ its Schwarzian has the one-sided value
\[
 \Sch T_\beta(0)=-\frac25(1+\beta^4).
\]
\end{proposition}
\begin{proof}
Factor $T_\beta=B_\beta\circ A$, where
\[
 A(u)=\tan^2\sqrt u,\qquad
 B_\beta(v)=\beta^2\tanh^2(\beta\sqrt v).
\]
Writing $s=2\sqrt u$ and $t=2\beta\sqrt v$, direct differentiation
gives
\[
 \Sch A(u)=\frac{3+s^2-3s^2/\sin^2s}{8u^2},\qquad
 \Sch B_\beta(v)=\frac{3-t^2-3t^2/\sinh^2t}{8v^2}.
\]
The strict inequalities
\[
 \left(\frac{s}{\sin s}\right)^2>1+\frac{s^2}{3},
 \qquad
 \left(\frac{t}{\sinh t}\right)^2>1-\frac{t^2}{3}
\]
hold for nonzero real $s$ away from zeros of $\sin s$, and for $t>0$,
respectively. For the first, the partial-fraction expansion of $\csc^2s$
gives $\csc^2s-s^{-2}>1/3$ for $0<|s|<\pi$, while larger $|s|$
are immediate. For the second, compare the positive coefficients of
$\sinh^2t$ with those of $t^2/(1-t^2/3)$ for $0<t<\sqrt3$;
for $t\geq\sqrt3$ the right side of the claimed inequality is
nonpositive. Hence both component Schwarzians are negative wherever
regular. The Schwarzian composition identity
\[
 \Sch(B_\beta\circ A)=
 (\Sch B_\beta)\circ A\,(A')^2+\Sch A
\]
proves the assertion away from the turning points. At zero the analytic
extensions satisfy $A'(0)=1$,
$\Sch A(0)=-2/5$, and
$\Sch B_\beta(0)=-2\beta^4/5$, giving the stated value.

\end{proof}

\section{The lower parameter range}\label{lower:sec}

Throughout this section $c<\beta<\pi$.

\subsection{The first period-two window}

On the positive exterior interval, put
\begin{equation}
 f_\beta(x)=H_\beta(\pi-x),\qquad c\leq x\leq\beta,
 \qquad b(\beta)=f_\beta(\beta).
 \label{lower:branch}
\end{equation}
The value $f_\beta(c)=\beta$ is a one-sided extension, used only in
arguments on closed intervals. The decreasing function $f_\beta$ has
a unique fixed point $p_\beta\in(c,\beta)$. Write
\begin{equation}
 \mu(\beta)=|f_\beta'(p_\beta)|.
 \label{lower:multiplier}
\end{equation}

The collision parameter $\beta_{\mathrm c}$ denotes a solution of
$b(\beta)=c$ in $(c,\pi)$.

\begin{lemma}
\label{lower:collision}
The parameter $\beta_{\mathrm c}$ exists and is unique. Moreover, $b(\beta)>c$ for
$c<\beta<\beta_{\mathrm c}$ and $b(\beta)<c$ for
$\beta_{\mathrm c}<\beta<\pi$.
\end{lemma}
\begin{proof}
With $\delta=\beta-c\in(0,c)$, the equation $b(\beta)=c$ is
equivalent to
\begin{equation}
 R(\delta):=2(c+\delta)\cot\delta
 -\log\left(1+\frac{2c}{\delta}\right)=0.
 \label{lower:collisionequation}
\end{equation}
Indeed, $\tan(\pi-\beta)=\cot\delta$, and
$2\artanh(c/\beta)=\log((\beta+c)/(\beta-c))$.
The limits are $R(0^+)=+\infty$ and $R(c^-)=-\log3<0$.
Furthermore,
\[
 R'(\delta)=-2\left[(c+\delta)\csc^2\delta-\cot\delta
             -\frac{c}{\delta(\delta+2c)}\right]<0,
\]
because
\[
 (c+\delta)\csc^2\delta-\cot\delta
 =\frac{c+\delta-\sin\delta\cos\delta}{\sin^2\delta}
 >\frac{c}{\sin^2\delta}
 >\frac{c}{\delta(\delta+2c)}.
\]
The signs of $R$ and $b-c$ agree, proving all the assertions.
\end{proof}

\begin{lemma}
\label{lower:twocriterion}
A regular two-cycle exists if and only if
$b(\beta)>c$ and $\mu(\beta)>1$. At $\beta=\beta_{\mathrm c}$,
$\mu(\beta_{\mathrm c})>1$.
\end{lemma}
\begin{proof}
A two-cycle with opposite signs would have both magnitudes in
$(0,c)$, since $g_\beta$ is positive on $(c,\beta)$. Its equations
would be $y=H_\beta(x)>x$ and $x=H_\beta(y)>y$, contradicting
Lemma~\ref{upper:concavity}. By oddness, it remains to consider
positive two-cycles, entirely contained in the exterior branch.

The Schwarzian derivative is
\[
 \Sch f_\beta(x)=2-2\beta^2\sec^4x<0.
\]
On any interval where both exterior iterates are defined, put
$K_\beta=f_\beta^2$. The composition rule gives
$\Sch K_\beta<0$, while $K_\beta'>0$. Thus
\[
 w=\frac1{\sqrt{K_\beta'}},\qquad
 w''=-\frac12(\Sch K_\beta)w>0.
\]
In particular, $\{K_\beta'>1\}=\{w<1\}$ is an interval,
$K_\beta-\id$ is successively nonincreasing, strictly increasing,
and nonincreasing, and it has at most three distinct zeros.
The last assertion follows from Rolle's theorem, since the strictly
convex function $w$ takes the value $1$ at most twice.

Suppose first that $b>c$. Then $f_\beta$ maps $[c,\beta]$ into itself,
and
\[
 K_\beta(c)=b>c,\qquad
 K_\beta(\beta)=f_\beta(b)<\beta.
\]
If $\mu>1$, the zero $p_\beta$ of $K_\beta-\id$ is an ascending
crossing, because $K_\beta'(p_\beta)=\mu^2>1$. The endpoint signs
force one further zero on each side. These are the only other zeros
and are exchanged by $f_\beta$, giving a regular two-cycle.
Conversely, a two-cycle and the fixed point would give three zeros
$r<p_\beta<s$. Rolle's theorem supplies points
$r_1\in(r,p_\beta)$ and $r_2\in(p_\beta,s)$ with $w(r_1)=w(r_2)=1$.
Strict convexity gives $w(p_\beta)<1$, hence $\mu>1$.

When $b=c$, the branch extension satisfies
$K_\beta(c)=c$ and $K_\beta(\beta)=\beta$. Together with $p_\beta$,
these are three zeros, and hence all the zeros. The same Rolle and
convexity argument gives $\mu>1$. The only branchwise two-cycle is
$c\leftrightarrow\beta$, which is not regular.

Finally, when $b<c$, put $d=f_\beta^{-1}(c)<\beta$. A positive
two-cycle would lie in $(c,d)$, where
\[
 K_\beta(c)=b<c,\qquad K_\beta(d)=\beta>d.
\]
The stated monotonicity pattern and these signs imply that
$K_\beta-\id$ has exactly one zero: it is negative before its
increasing part and positive after that part. This zero is
$p_\beta$, excluding a two-cycle.
\end{proof}

The flip parameter $\beta_{\mathrm f}$ denotes a solution of
$\mu(\beta)=1$ in $(c,\beta_{\mathrm c})$.

\begin{lemma}
\label{lower:flip}
The function $\mu$ is strictly increasing. The parameter
$\beta_{\mathrm f}$ exists and is unique, and
$\mu'(\beta_{\mathrm f})>0$.
\end{lemma}
\begin{proof}
Put $u=\pi-p_\beta$ and $z=\beta\tan u$. The fixed-point equation is
\begin{equation}
 G(\beta,z):=\beta\tanh z+\arctan(z/\beta)-\pi=0.
 \label{lower:fixedequation}
\end{equation}
The inequality \eqref{upper:tanhineq}, together with $\beta>1$, gives
\[
 G_\beta=\tanh z-\frac{z}{\beta^2+z^2}>0,
 \qquad
 G_z=\beta\operatorname{sech}^2z+\frac{\beta}{\beta^2+z^2}>0.
\]
Consequently $z'(\beta)<0$. Moreover,
\[
 \mu(\beta)=U(\beta,z(\beta)),\qquad
 U(\beta,z)=(\beta^2+z^2)\operatorname{sech}^2z,
\]
where
\[
 U_\beta=2\beta\operatorname{sech}^2z>0,\qquad
 U_z=2\operatorname{sech}^2z
       [z-(\beta^2+z^2)\tanh z]<0.
\]
The last inequality again follows from \eqref{upper:tanhineq}.
Hence $\mu'(\beta)>0$.

As $\beta\downarrow c$, the bounds $c<p_\beta<\beta$ imply
$z\to+\infty$, and therefore $\mu(\beta)\to0$.
Lemma~\ref{lower:twocriterion} gives
$\mu(\beta_{\mathrm c})>1$. Existence, uniqueness, and transversality
follow.
\end{proof}

\begin{theorem}
\label{lower:classification}
For $c<\beta<\pi$,
\begin{equation}
 2\in\Per(g_\beta)
 \quad\Longleftrightarrow\quad
 \beta_{\mathrm f}<\beta<\beta_{\mathrm c}.
 \label{lower:twowindow}
\end{equation}
Up to the collision parameter, the complete spectrum is
\begin{equation}
 \Per(g_\beta)=
 \begin{cases}
  \{1\},&c<\beta\leq\beta_{\mathrm f},\\
  \{1,2\},&\beta_{\mathrm f}<\beta<\beta_{\mathrm c},\\
  \{1\},&\beta=\beta_{\mathrm c}.
 \end{cases}
 \label{lower:initialspectra}
\end{equation}
The exterior fixed points undergo nondegenerate flips at
$\beta_{\mathrm f}$; at $\beta_{\mathrm c}$ their two-cycles reach
the poles and the endpoints.
\end{theorem}
\begin{proof}
Equation~\eqref{lower:twowindow} follows from
Lemmas~\ref{lower:collision}--\ref{lower:flip}. If $b\geq c$, both
exterior open intervals are invariant. A nonzero periodic orbit
cannot stay in the central interval, where
$|g_\beta(x)|=H_\beta(|x|)>|x|$, and cannot return there after
entering an exterior interval. Every such orbit consequently lies
in a continuous decreasing exterior branch. Its least period is
one or two, proving \eqref{lower:initialspectra}.

For the flip, use coordinates centred at $p_{\beta_{\mathrm f}}$ and
write the exterior branch at the critical parameter as
$v\mapsto-v+Av^2+Bv^3+O(v^4)$. The negative Schwarzian gives
\[
 A^2+B=-\frac16\Sch f_{\beta_{\mathrm f}}
                    (p_{\beta_{\mathrm f}})>0.
\]
The cubic term of the second iterate is $-2(A^2+B)v^3$.
Together with $\mu'(\beta_{\mathrm f})>0$, these are the
nondegeneracy conditions for a flip. Oddness supplies the reflected
flip. As $\beta\uparrow\beta_{\mathrm c}$, any limit of the two
positive cycle points is a zero of $K_{\beta_{\mathrm c}}-\id$.
The fixed point is a simple zero, since
$\mu(\beta_{\mathrm c})>1$, so the implicit function theorem
prevents the distinct cycle points from accumulating there.
Lemma~\ref{lower:twocriterion} leaves only the endpoints $c$ and
$\beta_{\mathrm c}$. Thus the limiting branchwise cycle is
$c\leftrightarrow\beta_{\mathrm c}$, with its reflected counterpart.
Neither is regular.
\end{proof}

For numerical evaluation of $\beta_{\mathrm f}$, set
$B_0(z)=\sqrt{\cosh^2z-z^2}$. The multiplier condition and
\eqref{lower:fixedequation} become
\begin{equation}
 \beta_{\mathrm f}=B_0(z),\qquad
 B_0(z)\tanh z+\arctan\!\frac{z}{B_0(z)}=\pi.
 \label{lower:flipscalar}
\end{equation}
The left-hand side of the second equation is strictly increasing
from zero to infinity: $B_0'(z)>0$, and its derivative is
\[
 B_0'(z)(\tanh z-z\operatorname{sech}^2z)
       +2B_0(z)\operatorname{sech}^2z>0.
\]
Equations~\eqref{lower:collisionequation} and
\eqref{lower:flipscalar} give the numerical approximations
\begin{equation}
 \beta_{\mathrm f}\approx2.666332266535787,
 \qquad
 \beta_{\mathrm c}\approx2.941812500854588.
 \label{lower:numerical}
\end{equation}

\begin{proposition}
\label{lower:four}
For every $\beta_{\mathrm c}<\beta<3c$, a regular four-cycle exists.
\end{proposition}
\begin{proof}
For $\beta\geq\pi$, use Proposition~\ref{upper:allhigher}.
Suppose $\beta_{\mathrm c}<\beta<\pi$, and put
$\alpha=H_\beta^{-1}(c)$. The function
\[
 J_\beta(x)=H_\beta(\pi-H_\beta(x))-x,
 \qquad \alpha\leq x\leq c,
\]
is continuous and strictly decreasing, with
\[
 J_\beta(\alpha)=\beta-\alpha>0,
 \qquad J_\beta(c)=b(\beta)-c<0.
\]
Its unique zero $x\in(\alpha,c)$ satisfies
$g_\beta^2(x)=-x$. The orbit is
\[
 x\longmapsto-H_\beta(x)\longmapsto-x
 \longmapsto H_\beta(x)\longmapsto x.
\]
Its four points are distinct and avoid the poles, since
$0<x<c<H_\beta(x)<\beta$.
\end{proof}

\subsection{The threshold for period three}
\label{three:sec}

Put
\begin{equation}
 h_\beta=H_\beta^{-1},\qquad
 \alpha_\beta=h_\beta(c),\qquad
 \gamma_\beta=h_\beta(\alpha_\beta).
 \label{three:inverselevels}
\end{equation}

The parameter $\beta_3$ denotes a solution in $(\beta_{\mathrm c},\pi)$ of
\begin{equation}
 b(\beta_3)=\alpha_{\beta_3},
 \qquad\text{equivalently}\qquad
 \pi-\beta_3=h_{\beta_3}\bigl(h_{\beta_3}(c)\bigr).
 \label{three:threshold}
\end{equation}
\begin{proposition}
\label{three:criterion}
The parameter $\beta_3$ exists and is unique. For $c<\beta<\pi$,
\begin{equation}
 3\in\Per(g_\beta)\quad\Longleftrightarrow\quad\beta>\beta_3.
 \label{three:ordinarycriterion}
\end{equation}
Consequently,
\begin{equation}
 \Per(g_{\beta_3})=\N\setminus\{2,3\},\qquad
 \Per(g_\beta)=\N\setminus\{2\}\quad(\beta_3<\beta<\pi).
 \label{three:spectra}
\end{equation}
\end{proposition}
\begin{proof}
For $\beta<\pi$, a central visit reverses the sign and an exterior
visit preserves it. A three-cycle cannot remain on a decreasing
exterior branch, and cannot have an odd number of central visits.
It therefore has exactly two central visits. Up to reflection and
cyclic permutation, it starts at a positive central point $x$, then
visits a negative central point and a positive exterior point. Its
admissible starting interval is precisely
$\gamma_\beta<x<\alpha_\beta$, and there
\[
 g_\beta^3(x)
 =H_\beta\bigl(\pi-H_\beta(H_\beta(x))\bigr).
\]
This return is strictly decreasing. Its endpoint limits are
$\beta$ at $\gamma_\beta$ and $b(\beta)$ at $\alpha_\beta$.
It has an interior fixed point if and only if
\begin{equation}
 b(\beta)<\alpha_\beta.
 \label{three:geometriccriterion}
\end{equation}
Such a point has least period three, since its itinerary includes
both signs. At equality the endpoint candidate satisfies
$g_\beta(\alpha_\beta)=-c$ and is not a regular periodic point.

It remains to prove that the equality in
\eqref{three:geometriccriterion} is crossed exactly once.
For $\beta\leq\beta_{\mathrm c}$, it cannot hold because
$b(\beta)\geq c>\alpha_\beta$.
First note that $\beta_{\mathrm c}>14/5$: the elementary bounds
$\pi>31/10$, $c<8/5$ and $\log2<7/10$ give
\[
 \frac{14}{5}\left(\pi-\frac{14}{5}\right)>\log2,
 \qquad b(14/5)>\frac{14}{5}\tanh(\log2)
                  =\frac{42}{25}>c.
\]
For $\beta\geq\beta_{\mathrm c}$ and $0\leq y\leq c$, the explicit
inverse \eqref{upper:inverse} gives
\[
 0<\partial_yh_\beta(y)
 =\frac{1}{(\beta^2-y^2)
       [1+(\artanh(y/\beta)/\beta)^2]}<\frac15.
\]
Moreover, $\artanh(y/\beta)<1$, and
\[
 0\leq-\partial_\beta h_\beta(y)
 \leq\frac{\artanh(y/\beta)}{\beta^2}
       +\frac{y}{\beta(\beta^2-y^2)}
 <\frac{25}{196}+\frac4{35}<\frac14.
\]
Writing $r(\beta)=h_\beta(h_\beta(c))$, the chain rule yields
$-3/10<r'(\beta)<0$. Thus
\[
 E(\beta):=\pi-\beta-r(\beta),\qquad E'(\beta)<-\frac7{10}.
\]
At $\beta=\beta_{\mathrm c}$, one has
$\pi-\beta_{\mathrm c}=\alpha_{\beta_{\mathrm c}}
>h_{\beta_{\mathrm c}}(\alpha_{\beta_{\mathrm c}})$ by
Lemma~\ref{upper:concavity}, whereas $E(\pi)<0$.
The unique zero is $\beta_3$. Since $H_\beta$ is increasing,
$b(\beta)<\alpha_\beta$ is equivalent to $E(\beta)<0$.
This proves \eqref{three:ordinarycriterion}.

For $\beta>\beta_3$, Theorem~\ref{thm:unimodal} and the absence of
period two in Theorem~\ref{lower:classification} give
\eqref{three:spectra}. At $\beta=\beta_3$, the continuous quotient
has the critical three-cycle
\[
 c^2\longmapsto\beta_3^2
     \longmapsto\alpha_{\beta_3}^2\longmapsto c^2.
\]
It is virtual for $g_{\beta_3}$. Nevertheless,
Lemmas~\ref{lem:ABC} and~\ref{lem:transfer}, applied to this quotient
cycle with strictly weaker target periods, give every regular
period at least four. Zero gives period one, while
\eqref{three:ordinarycriterion} and
Theorem~\ref{lower:classification} exclude three and two.
\end{proof}

Numerically, $\beta_3\approx3.123612109721915$.

\section{Realisation of the period spectra}\label{real:sec}

A \emph{homterval} is an interval on which every iterate is monotone.
The basin of a periodic attractor consists of the points converging to
that orbit; its immediate basin is the union of the basin components
meeting the orbit. One-sided attraction is included. An attractor is
\emph{essential} if its immediate basin contains a turning point.

Following \cite[Chapter~II, Section~4]{deMeloVanStrien1993}, identify
two points when the interval between them is covered by homtervals
disjoint from all essential attracting basins. The resulting monotone
quotient is the \emph{essential quotient}. Two maps are essentially
conjugate when their essential quotients are conjugate by an increasing
homeomorphism. A unimodal family is \emph{full} if it realises every
essential-conjugacy class of strictly unimodal maps with the same branch
orientations, provided no lap is collapsed and every periodic turning
point is attracting. These definitions retain the dynamics inside an
essential attracting basin, including the orientation of its return.

\subsection{A full family containing the tangent quotients}

On the fixed interval $[0,\pi]$, put
\begin{equation}\label{real:P}
 P_\beta(r)=
 \begin{cases}
 \beta\lvert\tanh(\beta\tan r)\rvert,&r\ne c,\\
 \beta,&r=c,
 \end{cases}
 \qquad c\leq\beta\leq\pi.
\end{equation}
The map $r\mapsto r^2$ conjugates $P_\beta|_{[0,\beta]}$ to
$T_\beta$. Since $P_\beta([0,\pi])\subset[0,\beta]$, the larger domain
adds no periodic orbits. Introduce the auxiliary family
\begin{equation}\label{real:fullfamily}
 \widehat P_a=
 \begin{cases}
 (a/c)P_c,&0<a\leq c,\\
 P_a,&c\leq a\leq\pi.
 \end{cases}
\end{equation}

\begin{lemma}\label{real:full}
After an affine change of interval, the family
$\{\widehat P_a:0<a\leq\pi\}$ is full in the sense of
\cite[Chapter~II, Section~4]{deMeloVanStrien1993}.
\end{lemma}
\begin{proof}
I verify the hypotheses of Theorem~II.4.1 of that reference.
Every map has the same two strictly monotone laps, the unique turning
point $c$, and endpoint images zero. The family is continuous in the
$C^1$ topology. Indeed, near $c$ the deficit from the maximum, and its
derivatives in $r$, decay exponentially in $1/|r-c|$, uniformly for
$c\leq a\leq\pi$. Thus the maps have uniformly bounded Lipschitz
constants and are uniformly differentiable with derivative zero at $c$.

The remaining noncollapse condition is also satisfied. If Lipschitz
constants on subintervals of a lap of a fixed positive length tend to
zero, any positive limiting parameter would contradict strict
monotonicity of the limiting map. Hence the parameters tend to zero.
In that case \eqref{real:fullfamily} makes the Lipschitz constant on the
whole lap tend to zero. Finally, the normalised critical-value map is
$a\mapsto a/\pi$, a homeomorphism from $(0,\pi]$ onto $(0,1]$.
The full-family theorem applies. 
\end{proof}

A continuous nondecreasing surjection $h:I\to J$ is a monotone
semiconjugacy from $U:I\to I$ to $V:J\to J$ if $h\circ U=V\circ h$.
Here $I,J$ are compact intervals and $U,V$ are continuous.

\begin{lemma}\label{real:quotients}
A monotone semiconjugacy gives $\Per(V)\subseteq\Per(U)$.
For $c<\beta\leq\pi$, passage to the essential quotient induces a
bijection on the periodic orbits of $P_\beta$, preserving least periods
and the return orientations of regular cycles.
\end{lemma}
\begin{proof}
If $y$ has least period $m$ under $V$, the nonempty compact interval
$J_y=h^{-1}(y)$ satisfies $U^m(J_y)\subseteq J_y$.
The intermediate value theorem gives a fixed point of $U^m$ in $J_y$.
Its least period is $m$, since its image under $h$ has least period $m$.

For the second assertion, direct differentiation gives
\begin{equation}\label{real:Schwarzian}
 \Sch P_\beta(r)=2-2\beta^2\sec^4r<0
 \qquad(r\ne c).
\end{equation}
The endpoint $0$ is repelling, since $P_\beta'(0)=\beta^2>1$,
and the other endpoint maps to $0$. Singer's theorem therefore makes
every periodic attractor essential \cite{Singer1978}. An interval of
periodic points would make an iterate the identity there, contradicting
the strictly negative Schwarzian composition rule.

By the homterval lemma \cite[Chapter~II, Lemma~3.1]{deMeloVanStrien1993},
a nontrivial essential-equivalence class containing a periodic point
would give a monotone return on a nondegenerate interval. Indeed, a
suitable even multiple of the period gives overlapping iterates of a
homterval containing that point. After squaring the return if
necessary, it is increasing. It either fixes an interval or has an
interval of points converging to a periodic orbit. The first alternative
is excluded by the Schwarzian argument; the second would place points
of the collapsed class in an essential attracting basin, contrary to
the definition of the quotient. Thus every periodic point has a
singleton fibre. Together with the first assertion this gives a
bijection of periodic orbits preserving least periods.
The quotient is order preserving, so it also preserves increasing and
decreasing local returns. 
\end{proof}

\subsection{Models with orientation-reversing cycles}

\begin{lemma}\label{real:models}
For every integer $N\geq1$ there is a continuous, strictly unimodal
map $G_N$, with both endpoints mapping to the left endpoint, such that
\[
 \Per(G_N)=S(N).
\]
Its turning point is nonperiodic and belongs to the immediate basin
of an attracting $N$-cycle with orientation-reversing return. The same
period set and that cycle survive in its essential quotient.
\end{lemma}
\begin{proof}
For $N\geq3$, start with the connect-the-dots map of the unimodal
\v{S}tefan $N$-cycle. It has period set $S(N)$; the odd cycles and
their iterated square roots are described in
\cite[Section~3]{BlokhCoven1996}. Its turning point $d$ belongs to
the distinguished $N$-cycle $O$. Extend the map beyond the convex hull
of $O$, if necessary, by strictly monotone affine branches so that the
new left endpoint is fixed and the new right endpoint maps to it.
On the added left interval the map lies strictly above the diagonal;
the added right interval maps into the original core or the added
left interval. These extensions add only the fixed endpoint.

For $N=2$ one can take explicitly the piecewise affine map through
\[
 (0,0),\quad(1,2),\quad(2,1),\quad(3,0).
\]
Its turning point belongs to the two-cycle $1\leftrightarrow2$,
and its period set is $\{1,2\}$. Denote either starting map by $F$.

Expand every point of the countable, backward-invariant set
\[
 E=\bigcup_{k\geq0}F^{-k}(O)
\]
into a nondegenerate closed interval $J_x$, assigning positive lengths
with finite sum. Ordered insertion of these intervals produces an
interval $\widetilde I$ and a monotone surjection
$h:\widetilde I\to I$ with fibres $J_x$ for $x\in E$ and singleton
fibres elsewhere. For $x\in E\setminus\{d\}$ define
$G:J_x\to J_{F(x)}$ to be affine onto, with the same orientation as
the corresponding branch of $F$. On singleton fibres define $G$ by
$hG=Fh$. Backward invariance of $E$ makes this definition possible.

Let $A:J_{F(d)}\to J_d$ be the composition of the $N-1$ affine
maps along the remainder of $O$, and let $s\in\{+,-\}$ be its
orientation. In normalised coordinates on these intervals, put
\begin{equation}\label{real:returnmodel}
 \begin{split}
 R_+(x)&=
 \begin{cases}
 2x,&0\leq x\leq1/4,\\
 \dfrac23(1-x),&1/4\leq x\leq1,
 \end{cases}\\
 R_-(x)&=1-R_+(1-x),
 \qquad G|_{J_d}=A^{-1}\circ R_s.
 \end{split}
\end{equation}
For $s=+$, both endpoints of $R_s$ are zero; for $s=-$ they are
one, and $A^{-1}$ reverses order. Hence both endpoints of $J_d$
map to the \emph{lower} endpoint of $J_{F(d)}$, as required by the
two limits at the maximum of $F$. The map on $J_d$ has a strict
maximum in either case. At every other inserted interval, the affine
map has exactly the endpoint values prescribed by the neighbouring
branch. These endpoint matches, summability of the inserted lengths,
and monotonicity on each lap prove continuity and strict unimodality
of $G$.

By construction,
\[
 G^N|_{J_d}=R_s.
\]
The map $R_+$ has only the fixed points $0$ and $2/5$.
Every point in $(0,1)$ eventually enters $[1/3,1/2]$, where the
map is an affine contraction of slope $-2/3$; the endpoint $1$
maps to $0$. Thus the fixed point $2/5$ is attracting, with return
derivative $-2/3$,
and the turning point is in its immediate basin but is not periodic.
Reflection gives the corresponding assertions for $R_-$.
Consequently $G$ has an essential attracting $N$-cycle with
orientation-reversing return, and its new turning point is nonperiodic.

A periodic point of $F$ outside $E$ has a singleton fibre, so its
period is unchanged. A periodic point of $F$ inside $E$ belongs to
$O$. A periodic lift over $O$ has period $N$ times a period of
$R_s$, hence exactly $N$. This proves $\Per(G)=S(N)$.
For $N=1$ take $G_1=R_+$ directly.

The new attracting cycle is essential, so it survives the essential
quotient with period $N$ and orientation-reversing return. By
Lemma~\ref{real:quotients}, the quotient cannot have periods outside
$S(N)$; the surviving $N$-cycle and Sharkovsky's theorem give the
reverse inclusion. A neighbourhood of the turning point lies in
the retained basin, so no whole lap is collapsed. Thus these models
satisfy the target hypotheses of the full-family theorem.
\end{proof}

\begin{proposition}\label{real:regularmodels}
For each $N\geq1$ there exists $\beta\in(c,\pi)$ for which
$P_\beta$ has period set $S(N)$, a regular orientation-reversing $N$-cycle,
and a nonperiodic turning point. There also exists
$\beta\in(c,\pi)$ with
\[
 \Per(P_\beta)=S(2^\infty)
\]
and a nonperiodic turning point.
\end{proposition}
\begin{proof}
Apply Lemma~\ref{real:full} to $G_N$. Its only turning point is
nonperiodic, and no lap lies in a collapsed class, so all target
conditions are satisfied. Essential conjugacy preserves the retained
essential attracting basin and its orientation-reversing cycle. The
turning point has a nonperiodic image in the conjugate quotient, so it cannot be
periodic in the family member. Lemma~\ref{real:quotients} gives the
asserted period set.

For $a\leq c$, the range of $\widehat P_a$ lies in $[0,a]$, where
the map is increasing. It has no nontrivial cycles and no regular fixed
point with orientation-reversing return. Thus the orientation-reversing
cycle supplied by $G_N$ forces $a>c$, including when $N=1$. At $a=\pi$, the critical orbit
is $c\mapsto\pi\mapsto0\mapsto0$, with $0$ repelling; it cannot
correspond to the essential attractor of $G_N$. Hence $a<\pi$.

For the infinite dyadic set, use the standard infinitely
period-doubling quadratic map, with period set $S(2^\infty)$ and
recurrent, nonperiodic critical point; see
\cite[Chapter~VI, introduction, and Section~II.5]{deMeloVanStrien1993}.
Its essential quotient preserves its periods and critical orbit.
Apply the same full-family theorem and
Lemma~\ref{real:quotients}. The parameters $a\leq c$ are excluded
by nontrivial periods, and $a=\pi$ by its eventually fixed critical
orbit. The realised critical point cannot be periodic, since its
image in the essentially conjugate model is nonperiodic.
\end{proof}

\subsection{Passage to the regular tangent periods}

\begin{proposition}\label{real:realisation}
Every set $S(N)\setminus\{2\}$, $N\geq1$, and
$S(2^\infty)\setminus\{2\}$ occurs as $\Per(g_\beta)$ at some
parameter $c<\beta<\pi$.
\end{proposition}
\begin{proof}
All quotient cycles in Proposition~\ref{real:regularmodels} are
regular, because its turning point is nonperiodic.

First suppose that $N$ is not a power of two. Realise the model
with quotient period set $S(N)$ and an orientation-reversing $N$-cycle.
The equality clause in Lemma~\ref{lem:ABC}, followed by
Lemma~\ref{lem:transfer}, gives a regular cycle of period $N$.
The forcing theorem gives $S(N)\setminus\{2\}$.
Conversely, a lifted period is $n$ or $2n$ for some $n\in S(N)$.
For nondyadic $N$, the set $S(N)$ is closed under doubling, so
no period outside it can occur. Period two is absent by
Theorem~\ref{lower:classification}, because period $N>2$ is present.

For $N=2^k$ with $k\geq2$, instead realise a quotient model with
period set $S(2^{k-1})$ and an orientation-reversing cycle of period $2^{k-1}$.
Since $2^{k-1}$ is even, that cycle lifts to period $2^k$ by
\eqref{eq:period-rule}. Every lifted period is a power of two at
most $2^k$. Forcing and the absence of period two therefore give
exactly $S(2^k)\setminus\{2\}$.

To realise $S(1)\setminus\{2\}=S(2)\setminus\{2\}=\{1\}$,
use the model with quotient period set $\{1\}$.
For $c<\beta<\pi$, strict concavity of
$r\mapsto\beta\tanh(\beta\tan r)$ on $[0,c]$ gives
$P_\beta(r)\geq(\beta/c)r>r$ for $0<r\leq c$.
Thus every nonzero fixed point of $P_\beta$ lies on its decreasing
lap and has orientation-reversing return. It lifts to period one;
zero is fixed too.

Finally, for the infinite dyadic quotient model, every lifted
period is dyadic and lifted periods are unbounded. Forcing gives
every power of two greater than two, while
Theorem~\ref{lower:classification} excludes two. This gives
$S(2^\infty)\setminus\{2\}$.
\end{proof}

\section{The upper parameter range}
\label{upper:sec}

Throughout this section, $\pi\leq\beta<3c$.

\subsection{A covering for all periods greater than two}

\begin{proposition}
\label{upper:allhigher}
Every integer $n\geq3$ belongs to
$\Per(g_\beta)$.
\end{proposition}

\begin{proof}
Set $a=H_\beta^{-1}(\pi)$, so that $a<c$ for $\beta>\pi$ and $a=c$
for $\beta=\pi$. Consider
\[
 \begin{split}
 J_1&=[-\pi,-\pi+a],\qquad J_2=[-a,0],\\
 J_3&=[0,a],\qquad\quad\, J_4=[\pi-a,\pi].
 \end{split}
\]
On these intervals use the continuous decreasing branches of
$g_\beta$, with their one-sided extensions at the endpoints.
Oddness and \eqref{upper:positivebranches} give
\[
 g_\beta(J_1)=g_\beta(J_3)=[-\pi,0],\qquad
 g_\beta(J_2)=g_\beta(J_4)=[0,\pi].
\]
In particular, the indicated interval coverings have adjacency matrix
\begin{equation}
 \mathsf C=\begin{pmatrix}
 1&1&0&0\\
 0&0&1&1\\
 1&1&0&0\\
 0&0&1&1
 \end{pmatrix}.
 \label{upper:covermatrix}
\end{equation}

\begin{figure}[htbp]
\centering
\includegraphics[width=0.54\textwidth]{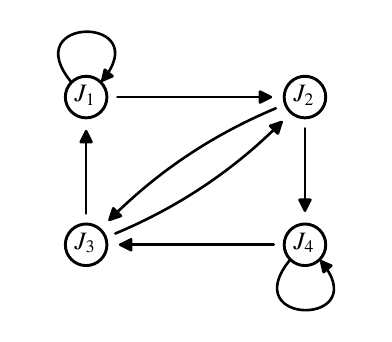}
\caption{Directed covering graph corresponding to
\eqref{upper:covermatrix}.  An arrow $J_i\to J_j$ means that the branch
image $g_\beta(J_i)$ covers $J_j$.}
\label{fig:markov-four-interval}
\end{figure}

For $n\geq3$, the cyclic word $4^{\,n-2}32$ follows these coverings.
Composing the inverse branches along this word gives a continuous map
from $J_4$ into itself. It has a fixed point, whose branchwise orbit
realises the word.

This orbit lies in the interiors of all its prescribed intervals.
To see this, the relevant endpoint images are
\[
 0\mapsto0,\qquad
 a\mapsto-\pi,\qquad -a\mapsto\pi,\qquad
 \pi-a\mapsto\pi,\qquad \pi\mapsto0.
\]
The symbol $3$ must be followed by $2$, so its point cannot be $a$.
It cannot be $0$, since $0$ stays fixed and the word visits $J_4$.
The point with symbol $2$ cannot be $0$ for the same reason. If it
were $-a$, its image would be $\pi$ and the following image would
be $0$, again incompatible with the cyclic word. Finally, a point
with symbol $4$ cannot be $\pi$, and if it were $\pi-a$, its next
two images would be $\pi$ and $0$. These observations also exclude
the poles when $a=c$.

The interiors of the prescribed intervals are disjoint. Hence the
orbit has a well-defined itinerary, and its least period is the
least period of the displayed cyclic word. That word contains
exactly one $3$ and one $2$, so it cannot be a repetition of a
shorter word. The resulting regular orbit has least period $n$.
\end{proof}

\FloatBarrier
\subsection{The reappearance of period two}

\begin{lemma}
\label{upper:samesign}
A regular two-cycle of $g_\beta$ cannot have both points of the
same sign.
\end{lemma}

\begin{proof}
By oddness, it suffices to exclude a positive two-cycle. Both of its
points would lie in $(c,\pi)$, where the exterior branch
$f_\beta(x)=H_\beta(\pi-x)$ is strictly decreasing. Let
\[
 a_1=f_\beta^{-1}(\pi),\qquad d=f_\beta^{-1}(c),
\]
with $a_1=c$ when $\beta=\pi$. Thus
$c\leq a_1<d<\pi$, and the two-cycle would lie in $(a_1,d)$.
The function $K_\beta=f_\beta^2$ is increasing there and extends
continuously to the endpoints, with
\begin{equation}
 K_\beta(a_1)=0<a_1,\qquad K_\beta(d)=\beta>d.
 \label{upper:hendpoints}
\end{equation}

The Schwarzian calculation and convexity argument in the proof of
Lemma~\ref{lower:twocriterion} apply on $(a_1,d)$: $\Sch K_\beta<0$
and $1/\sqrt{K_\beta'}$ is strictly convex. Hence $\{K_\beta'>1\}$
is an interval, and $K_\beta-\id$ is nonincreasing before it,
strictly increasing on it, and nonincreasing afterwards. By
\eqref{upper:hendpoints}, it is negative throughout the first part
and positive throughout the last part. It therefore has exactly
one zero.

The decreasing map $f_\beta$ has a unique fixed point $p\in(c,\pi)$,
because $f_\beta(c)=\beta>c$ and $f_\beta(\pi)=0<\pi$. Since
$f_\beta(p)=p\in(c,\pi)$, it follows that $p\in(a_1,d)$.
It is a zero of $K_\beta-\id$, and hence the only one. This excludes
a positive two-cycle.
\end{proof}

Define
\begin{equation}
 D_\beta(x)=H_\beta(x)-H_\beta^{-1}(x),\qquad
 M(\beta)=\max_{0\leq x\leq c}D_\beta(x).
 \label{upper:D}
\end{equation}
The inverse is evaluated only on $[0,c]\subset[0,\beta)$.

Write $x_\beta$ for a maximiser of $D_\beta$ on $[0,c]$, and let
$\beta_2$ denote a solution of $M(\beta)=\pi$ in $(\pi,3c)$.

\begin{lemma}
\label{upper:maximum}
The maximiser $x_\beta$ is unique and belongs to $(0,c)$.
The function $M$ is smooth and strictly increasing. The parameter
$\beta_2$ exists and is unique.
\end{lemma}

\begin{proof}
By Lemma~\ref{upper:concavity}, $H_\beta^{-1}$ is strictly convex
on $(0,c)$. Hence $D_\beta''<0$ there. Moreover,
\[
 D_\beta'(0)=\beta^2-\beta^{-2}>0,
 \qquad D_\beta'(c)=-(H_\beta^{-1})'(c)<0.
\]
Thus $D_\beta$ has a unique interior maximiser. Its second derivative
is nonzero, so the implicit function theorem shows that $x_\beta$
and $M(\beta)=D_\beta(x_\beta)$ depend smoothly on $\beta$.

For every fixed $x\in(0,c)$,
\[
 \partial_\beta H_\beta(x)
 =\tanh(\beta\tan x)
   +\beta\tan x\operatorname{sech}^2(\beta\tan x)>0.
\]
The same monotonicity holds at $x=c$, where $H_\beta(c)=\beta$.
Implicit differentiation of
$H_\beta(H_\beta^{-1}(x))=x$ gives
$\partial_\beta H_\beta^{-1}(x)<0$ for $0<x\leq c$.
It follows that $\partial_\beta D_\beta(x)>0$ for $x>0$, and hence
\[
 M'(\beta)=\partial_\beta D_\beta(x_\beta)>0.
\]

For $x<c$, $H_\pi(x)<\pi$, while
$D_\pi(c)=\pi-H_\pi^{-1}(c)<\pi$. Compactness gives $M(\pi)<\pi$.
On the other hand,
\[
 D_\beta(c)=\beta-H_\beta^{-1}(c)
 \longrightarrow\frac{3\pi}{2}-H_{3\pi/2}^{-1}(c)>\pi
 \quad\text{as }\beta\uparrow\frac{3\pi}{2},
\]
because $H_{3\pi/2}^{-1}(c)<c=\pi/2$. Continuity and strict
monotonicity prove existence and uniqueness of $\beta_2$.
\end{proof}

\begin{proposition}
\label{upper:twocriterion}
A regular two-cycle of $g_\beta$ exists if and only if
$M(\beta)\geq\pi$.
\end{proposition}

\begin{proof}
Suppose first that $D_\beta(x)=\pi$ for some $x\in(0,c)$. Put
\[
 z=H_\beta^{-1}(x),\qquad y=H_\beta(x)=\pi+z.
\]
Then $0<x<c$ and $\pi<y<\beta$. By
\eqref{upper:positivebranches} and oddness,
\[
 g_\beta(x)=-y,\qquad g_\beta(-y)=H_\beta(y-\pi)=x.
\]
Thus $\{x,-y\}$ is a regular two-cycle. If $M(\beta)\geq\pi$,
such an interior solution exists: $D_\beta(0)=0$, and its maximum
is attained in $(0,c)$ by Lemma~\ref{upper:maximum}.

Conversely, Lemma~\ref{upper:samesign} shows that a two-cycle has
opposite signs. Write it as $\{x,-y\}$, with $x,y>0$.
Both magnitudes belong to
$A=(0,c)$ or $C=(\pi,\beta)$, since
$g_\beta(x)=-y<0$ and $g_\beta(y)=-x<0$.
If both belong to $A$, strict monotonicity of $H_\beta$ forces
$x=y$; the remaining equation $H_\beta(x)=x$ contradicts
Lemma~\ref{upper:concavity}.

If the magnitudes lie in different intervals, interchange them if
necessary so that $x\in A$ and $y\in C$. The two-cycle equations
give $y=H_\beta(x)$ and $x=H_\beta(y-\pi)$, whence
$D_\beta(x)=\pi$ and $M(\beta)\geq\pi$.

Finally, if both belong to $C$, strict monotonicity of
$x\mapsto H_\beta(x-\pi)$ forces $x=y$. Writing $x=\pi+z$ gives
\[
 H_\beta(z)=\pi+z,\qquad 0<z<\beta-\pi.
\]
Let $\alpha=H_\beta^{-1}(c)$. The inequality
$H_\beta(z)>\pi>c$ implies $z>\alpha$, and therefore
\[
 D_\beta(c)=\beta-\alpha>\pi.
\]
Again $M(\beta)\geq\pi$. These cases exhaust all regular two-cycles.
\end{proof}

\begin{theorem}
\label{upper:classification}
The regular period spectrum is
\begin{equation}
 \Per(g_\beta)=
 \begin{cases}
  \mathbb N\setminus\{2\},&\pi\leq\beta<\beta_2,\\
  \mathbb N,&\beta_2\leq\beta<3\pi/2.
 \end{cases}
 \label{upper:spectrum}
\end{equation}
At $\beta=\beta_2$, two nondegenerate folds of regular two-cycles
occur, exchanged by reflection.
\end{theorem}

\begin{proof}
The fixed point $0$, Proposition~\ref{upper:allhigher},
Proposition~\ref{upper:twocriterion}, and
Lemma~\ref{upper:maximum} prove \eqref{upper:spectrum}.

For the bifurcation statement, let $x_*=x_{\beta_2}$ and
$y_*=H_{\beta_2}(x_*)$. The preceding proof gives
$0<x_*<c<\pi<y_*<\beta_2$ and the two-cycle
$\{x_*,-y_*\}$. In a neighbourhood of $(\beta_2,x_*)$, its return
equation is
\[
 R(\beta,x)=g_\beta^2(x)-x
 =H_\beta\bigl(H_\beta(x)-\pi\bigr)-x.
\]
Put $\Delta(\beta,x)=D_\beta(x)-\pi$. Since
$H_\beta(x)-\pi=H_\beta^{-1}(x)+\Delta(\beta,x)$, the fundamental
theorem of calculus gives the exact factorisation
\begin{equation}
 \begin{split}
 R(\beta,x)&=A(\beta,x)\Delta(\beta,x),\\
 A(\beta,x)&=\int_0^1
 H_\beta'\bigl(H_\beta^{-1}(x)+s\Delta(\beta,x)\bigr)\,ds>0.
 \end{split}
 \label{upper:foldfactor}
\end{equation}
All arguments of $H_\beta'$ in this formula remain in $(0,c)$
after the neighbourhood is sufficiently reduced.
At $(\beta_2,x_*)$,
\[
 \Delta=\partial_x\Delta=0,\qquad
 \partial_x^2\Delta<0,\qquad \partial_\beta\Delta>0.
\]
Hence
\[
 R=\partial_xR=0,\qquad
 \partial_x^2R=A\partial_x^2\Delta<0,\qquad
 \partial_\beta R=A\partial_\beta\Delta>0.
\]
These are the nondegeneracy conditions for a fold of fixed points
of $g_\beta^2$. The corresponding points have least period two,
because their first images have the opposite sign. Oddness gives
a second fold at the reflected cycle $\{-x_*,y_*\}$, which is
distinct from the first. All these points lie away from the poles.
\end{proof}

The defining equation for the threshold can be written explicitly as
\begin{equation}
 \max_{0\leq x\leq\pi/2}
 \left[
 \beta\tanh(\beta\tan x)
 -\arctan\!\left(\frac{1}{\beta}
     \operatorname{artanh}\frac{x}{\beta}\right)
 \right]=\pi,
 \label{upper:thresholdexplicit}
\end{equation}
where the first term at $x=\pi/2$ is interpreted as $\beta$.
Solving the equations $D_\beta(x)=\pi$ and
$\partial_xD_\beta(x)=0$ gives the numerical approximations
\begin{equation}
 \begin{split}
 \beta_2&\approx3.228159427807437,\\
 x_*&\approx0.807791455418621,\\
 -y_*&\approx-3.220624889770692.
 \end{split}
 \label{upper:numerical}
\end{equation}

\section{Proof of the main theorem}\label{sec:incomparable}

\begin{proof}[Proof of Theorem~\ref{thm:main}]
For $c<\beta\leq\pi$, the forcing implication is
Theorem~\ref{thm:unimodal}. For $\pi\leq\beta<3c$, every target
other than two is present by Proposition~\ref{upper:allhigher} and the
fixed point zero.

In the lower range, Theorem~\ref{lower:classification} shows that
period two occurs only with period one. Every remaining spectrum is
terminal in the Sharkovsky order with two removed. Such a set is a
tail $S(n)\setminus\{2\}$ or the infinite dyadic tail
$S(2^\infty)\setminus\{2\}$. Proposition~\ref{real:realisation}
realises all of them, and the nonempty interval
$(\beta_{\mathrm f},\beta_{\mathrm c})$ realises $\{1,2\}$.
The upper classification in Theorem~\ref{upper:classification} adds
only $\N$.

For $m,n\ne2$ with $m\Sh n$, a parameter realising
$S(n)\setminus\{2\}$ has period $n$ and lacks period $m$.
Thus no reverse implication holds. The spectrum at $\beta=\pi$ is
$\N\setminus\{2\}$, whereas the lower two-cycle window has spectrum
$\{1,2\}$. Hence two is incomparable with every period greater than two.
Finally, $\{1\}$ excludes any further implication from one.
\end{proof}

\begin{table}[htbp]
\centering
\renewcommand{\arraystretch}{1.2}
\begin{tabular}{@{}ll@{}}
\toprule
Parameter & Regular period spectrum\\
\midrule
$c<\beta\leq\beta_{\mathrm f}$ & $\{1\}$\\
$\beta_{\mathrm f}<\beta<\beta_{\mathrm c}$ & $\{1,2\}$\\
$\beta=\beta_{\mathrm c}$ & $\{1\}$\\
$\beta_{\mathrm c}<\beta<\beta_3$ & Restricted tails containing $4$ and excluding $2,3$\\
$\beta=\beta_3$ & $\N\setminus\{2,3\}$\\
$\beta_3<\beta<\beta_2$ & $\N\setminus\{2\}$\\
$\beta_2\leq\beta<3c$ & $\N$\\
\bottomrule
\end{tabular}
\caption{The parameter regimes, with
$c<\beta_{\mathrm f}<\beta_{\mathrm c}<\beta_3<\pi<\beta_2<3c$.}
\label{fig:period-regimes}
\end{table}

\FloatBarrier
\section{Conclusions}\label{sec:context}

The reflection quotient transfers interval period forcing to the
discontinuous real return map. The orientations of the quotient returns
account for the exceptional role of period two.

For the original meromorphic map, the result gives an immediate
classification on the invariant cross $\mathbb R\cup i\mathbb R$.
Every nonzero regular $g_\beta$-cycle of least period $p$ belongs to a
$\mathcal F_{i\beta}$-cycle of least period $2p$. Indeed, successive
iterates alternate between the two axes, and an earlier even return
would contradict the least period $p$. Conversely, every nonzero cycle
on the cross has this form. The zero cycle remains fixed. In particular,
the isolated role of period two for the real return becomes the isolated
role of period four among the nonzero cycles on the cross.

The reflection quotient also exists for general complex parameters.
With $w\in\mathbb C$, define
\[
 \mathcal Q_\lambda(w)=\lambda^2\tan^2\sqrt w.
\]
The square removes the choice of square root, so
$\mathcal Q_\lambda$ is meromorphic and
$q\circ\mathcal F_\lambda=\mathcal Q_\lambda\circ q$.
A nonzero regular quotient cycle lifts to two cycles of its own period
or to one cycle of twice that period, by the same two-point-fibre
argument as in Proposition~\ref{prop:lift}. On the imaginary parameter
slice, $T_\beta$ is the continuous real extension of
$\mathcal Q_{i\beta}^{\,2}$ to $[0,\beta^2]$.

This identifies two distinct ingredients in an extension to complex
dynamics: the reflection quotient persists, while the period forcing
uses the order of an invariant real interval. If the cycle
multiplier is different from one, the holomorphic implicit function
theorem continues it locally with its least period. Relating these
continuations to hyperbolic components and to collisions of asymptotic
orbits would connect the present fixed-parameter classification with
the theory of the complex tangent family
\cite{DevaneyKeen1988,KeenKotus1997,KeenKotus2002} and with the
bifurcation analysis of
\cite{ChenJiangKeen2018}. Chen, Jiang and Keen
\cite{ChenJiangKeen2026} further establish transversality at virtual
centres of shell components, where an asymptotic value eventually
reaches a pole, in dynamically natural parameter slices.

\appendix

\section{Markov matrices and return signs}\label{sec:markov}

A finite Markov presentation records allowed transitions between finitely
many intervals. Consider a regular quotient subsystem with such a
presentation, refined so that $\sigma$ is constant on each source
interval. Let $\mathsf A_+$ and $\mathsf A_-$ count transitions with
sign $+1$ and $-1$, respectively, and put
$\mathsf A=\mathsf A_++\mathsf A_-$ and
$\mathsf B=\mathsf A_+-\mathsf A_-$.
Adding the two possible signs of a lifted point gives the matrix
\[
 \widetilde{\mathsf A}=
 \begin{pmatrix}\mathsf A_+&\mathsf A_-\\
                 \mathsf A_-&\mathsf A_+\end{pmatrix}.
\]
On vectors $(v,v)$ and $(v,-v)$ it acts as $\mathsf A$ and
$\mathsf B$, respectively. With $I$ the identity matrix and $t$ an
indeterminate, this gives
\begin{equation}\label{eq:factorisation}
 \det(I-t\widetilde{\mathsf A})
 =\det(I-t\mathsf A)\det(I-t\mathsf B).
\end{equation}
For a square matrix $\mathsf D$, write $\rho(\mathsf D)$ for its
spectral radius. The entrywise inequality
$|\mathsf B|\leq\mathsf A$ implies
$\rho(\mathsf B)\leq\rho(\mathsf A)$ and therefore
$\rho(\widetilde{\mathsf A})=\rho(\mathsf A)$.
The signed matrix distinguishes the two possible lifts without
changing the exponential growth rate.

Let $C_n^+$ and $C_n^-$ count the actual nonzero quotient cycles of
least period $n$ and return sign $+1$ and $-1$. Let $C_n(F)$ count
the lifted cycles, including zero, and let $\mathbf1_E$ be one when
$E$ holds and zero otherwise. Proposition~\ref{prop:lift} gives
\[
 C_n(F)=2C_n^+ +\mathbf1_{\{n=1\}}+
 \begin{cases}
 C_{n/2}^-,&n\text{ even},\\
 0,&n\text{ odd}.
 \end{cases}
\]
When the zero cycle is excluded from the subsystem, the term
$\mathbf1_{\{n=1\}}$ is omitted. Periodic boundary points with more than one symbolic name are
counted once. This sign decomposition complements the matrix methods
for odd discontinuous maps in \cite{Oliveira2015}.

\section*{Declarations}
\noindent\textbf{Funding.} The author was partially supported by
FCT---Funda\c{c}\~ao para a Ci\^encia e a Tecnologia, I.P., through
CAMGSD---Centro de An\'alise Matem\'atica, Geometria e Sistemas Din\^amicos,
under project UID/04459/2025 (DOI: 10.54499/UID/04459/2025), and by
the Recovery and Resilience Plan (PRR), project UID/PRR/04459/2025
(DOI: 10.54499/UID/PRR/04459/2025), funded through NextGenerationEU.

\smallskip
\noindent\textbf{Author contributions.} Single authorship. The author
is solely responsible for the mathematical results and the final manuscript.

\smallskip
\noindent\textbf{Competing interests.} The author declares that he has
no competing interests.

\smallskip
\noindent\textbf{Declaration of generative AI use.} Generative AI tools
were used to assist with
the editing of the manuscript. The author takes full
responsibility for the mathematical content, bibliographic references,
and final text.

\smallskip
\noindent\textbf{Ethical approval and consent.} Not applicable.

\smallskip
\noindent\textbf{Data availability.} No external datasets were used.

\smallskip
\noindent\textbf{Code availability.} The Wolfram Mathematica code for
the numerical thresholds and figures is archived on Zenodo:
\url{https://doi.org/10.5281/zenodo.23691663}.

\bibliographystyle{plain}
\bibliography{tangent_periods_research_note}
\end{document}